\documentclass[12pt,english]{amsart}
\usepackage{lmodern}

\usepackage[T1]{fontenc}
\usepackage[latin9]{inputenc}
\usepackage{mathtools}
\usepackage{amstext}
\usepackage{amsthm}
\usepackage{amssymb}
\usepackage[hidelinks]{hyperref}

\makeatletter
\numberwithin{equation}{section}
\numberwithin{figure}{section}
\usepackage{enumitem}
\theoremstyle{plain}
\newtheorem{thm}{\protect\theoremname}

\usepackage{fullpage}
\usepackage{amsfonts}
\usepackage{pdfsync}
\usepackage{tikz}
\usetikzlibrary{decorations.markings,decorations.pathmorphing}
\usetikzlibrary{arrows,arrows.meta,shapes.geometric,positioning,decorations.pathreplacing}
\usepackage{placeins}

\usepackage{caption}
\tikzset{->-/.style={decoration={markings,mark=at position #1 with {\arrow{stealth}}},postaction={decorate}}}
\tikzset{-<-/.style={decoration={markings,mark=at position #1 with {\arrow{stealth reversed}}},postaction={decorate}}}

\usepackage{algorithmic}
\usepackage{algorithm}

\usepackage{fancyhdr}
\usepackage{color}

\newtheorem{Claim}{Claim}[section]

\newtheorem{lemma}{Lemma}[section]

\theoremstyle{definition}
\usepackage[normalem]{ulem}
\usepackage{babel}
\def\ex{{\rm ex}}
\def\EX{{\rm EX}}
\def\ora{\overrightarrow}
\def\olra{\overleftrightarrow}

\providecommand{\lemmaname}{Lemma}
\providecommand{\theoremname}{Theorem}

\makeatother

\begin{document}
\title{Tur\'an numbers for directed paths}

\author{Liang Zhang}
\address{Center for Combinatorics and LPMC, Nankai University, Tianjin 300071, P.R.China.}
\email{1120240010@mail.nankai.edu.cn}
\thanks{Research of the author is supported  by the Fundamental and Interdisciplinary Disciplines Breakthrough Plan of the Ministry of Education of China (JYB2025XDXM207).}
\date{}

\begin{abstract}

For a digraph $\ora{F}$, let $\ex(n,\ora{F})$ denote the maximum number of arcs in an $n$-vertex digraph containing no copy of $\ora{F}$. Let $\ora{P_{k+1}}$ denote the directed path on $k+1$ vertices. In this paper, we determine $\ex(n,\ora{P_{k+1}})$ for all $k\ge1$ and $n\ge k+1$, and characterize all extremal digraphs for $k\ge4$. Together with the known results for $\ora{P_3}$ and $\ora{P_4}$, this completes the characterization of extremal digraphs for all directed paths.


\end{abstract}
\keywords{Tur\'an number, directed path, extremal digraph, strong component}
\maketitle

\section{Introduction}\label{sec:intro}

Given a digraph $\ora{F}$, a digraph $G$ is called $\ora{F}$-free if it contains no copy of $\ora{F}$ as a subdigraph. The Tur\'an number $\ex(n,\ora{F})$ is the maximum number of arcs in an $n$-vertex $\ora{F}$-free digraph. An $n$-vertex $\ora{F}$-free digraph with $\ex(n,\ora{F})$ arcs is called an extremal digraph for $\ora{F}$. We write $\EX(n,\ora{F})$ for the family of extremal digraphs. 

Let $K_k$, $P_k$, and $C_k$ denote the complete graph, path, and cycle on $k$ vertices, respectively, and let $\olra{K_k}$, $\ora{P_k}$, and $\ora{C_k}$ denote the corresponding complete digraph, directed path, and directed cycle, respectively. For a graph $G$, let $\olra{G}$ denote the digraph obtained
from $G$ by replacing each edge with two oppositely directed arcs. Let $S_k$ denote the star on $k+1$ vertices, and let $\overline{K}_{n}$ denote the empty graph on $n$ vertices. 

For a digraph $\ora{D}$, let $V(\ora{D})$ and $A(\ora{D})$ denote its vertex set and arc set, respectively. The cardinality of a set $S$ is denoted by $|S|$, and $a(\ora{D})=|A(\ora{D})|$. For $U\subseteq V(\ora{D})$, let $\ora{D}[U]$ denote the subdigraph induced by $U$. For disjoint sets $U,W\subseteq V(\ora{D})$, let $a_{\ora{D}}[U,W]$ denote the number of arcs
in $\ora{D}$ with one endpoint in $U$
and the other in $W$. Let $N_U^+(v)=\{u\in U:vu\in A(\ora{D})\}$ and $N_U^-(v)=\{u\in U:uv\in A(\ora{D})\}$. We use $G_1\cup G_2$ (resp. $\ora{D_1}\cup\ora{D_2}$) to denote
the disjoint union of two graphs $G_1$ and $G_2$
(resp. digraphs $\ora{D_1}$ and $\ora{D_2}$), and $kG$ (resp. $k\ora{D}$)
to denote the disjoint union of $k$ copies of $G$
(resp. $\ora{D}$). A strong component is a maximal strongly connected induced subdigraph.

For disjoint vertex sets $U,W\subseteq V(\ora{D})$,
we write $U\rightarrow W$ if $uw\in A(\ora{D})$
for every $u\in U$ and $w\in W$, and
$U\nrightarrow W$ if $uw\notin A(\ora{D})$
for every $u\in U$ and $w\in W$.
The notation $U\mapsto W$ means that
$U\rightarrow W$ and $W\nrightarrow U$.
If $U$ or $W$ consists of a single vertex,
we simply use that vertex in place of the set.

The corresponding problem for undirected paths is classical. Erd\H{o}s and Gallai~\cite{ErdosGallai1959} proved that an $n$-vertex graph containing no path on $k+1$ vertices has at most $(k-1)n/2$ edges. 

Let $n,k$ be positive integers with $n=qk+r$, where $0\le r<k$. Define $\Gamma_{n,k}=qK_k\cup K_r$.
If $k\ge3$ is odd and $r=\frac{k\pm1}{2}$, then for $0\le\ell\le q$, let $\Gamma_{n,k,\ell}=(q-\ell)K_k\cup\left(K_{\frac{k-1}{2}}\vee\overline{K}_{\ell k+r-\frac{k-1}{2}}\right)$,
where $\vee$ denotes the join of two vertex-disjoint graphs. Clearly, $\Gamma_{n,k,0}=\Gamma_{n,k}$.

Faudree and Schelp~\cite{FaudreeSchelp1975} subsequently determined the exact value and all extremal graphs for every $n$ and $k$. 

\begin{thm}\cite{FaudreeSchelp1975}\label{cite1}
    Let $n,k$ be positive integers with $n=qk+r$, where $0\le r<k$. Then $$\ex(n,P_{k+1})=\frac{k-1}{2}n-\frac{r(k-r)}{2}.$$ Moreover, $\EX(n,P_{k+1})=\{\Gamma_{n,k}\}$ except when $k\ge3$ is odd and $r=\frac{k\pm1}{2}$, in which case $\EX(n,P_{k+1})=\{\Gamma_{n,k,\ell}:0\le\ell\le q\}$.
\end{thm}

The study of Tur\'an-type problems for digraphs was initiated by Brown and Harary \cite{BrownHarary1970}, who determined the Tur\'an numbers and extremal digraphs for complete digraphs and tournaments. Brown, Erd\H{o}s and Simonovits
\cite{BrownErdosSimonovits1973}
studied Tur\'an-type problems for general families of digraphs and obtained asymptotic extremal results.


Let $\ora{\mathcal H_2}(n,k-1)$ denote the family
of digraphs obtained from
$\olra{K_{k-1}}\cup\overline{K}_{n-k+1}$
by adding all arcs from one part to the other.
Let $T_{n,k}$ denote the Tur\'an graph, i.e., the balanced
complete $k$-partite graph on $n$ vertices, and let
$t_{n,k}$ denote its number of edges.
By Tur\'an's theorem~\cite{Turan1954},
$\ex(n,K_{k+1})=t_{n,k}$. Let $\ora{\mathcal T_{n,k}}$ denote the family of digraphs
obtained by orienting all edges of $T_{n,k}$
from earlier parts to later parts. For two vertex-disjoint digraphs $\ora{D_1}$ and $\ora{D_2}$,
let $\ora{D_1}\rightarrow\ora{D_2}$ denote the digraph obtained
from $\ora{D_1}\cup\ora{D_2}$ by adding all arcs from
$V(\ora{D_1})$ to $V(\ora{D_2})$.

Several special cases of the Tur\'an problem for directed
paths were studied by Bermond et al.~\cite{BermondEtAl1980},
Sotteau and Wojda \cite{SotteauWojda1986},
and Zhou and Li \cite{ZhouLi2023}.
The following theorem summarizes some of their results.

\begin{thm}\cite{BermondEtAl1980,SotteauWojda1986,ZhouLi2023}\label{cite2}

(1) Let $k\ge 3$. Then $\ex(k+1,\ora{P_{k+1}})=k(k-1)$ and $$\EX(k+1,\ora{P_{k+1}})=\left\{\begin{array}{lll}\ora{\mathcal H_2}(4,2)
\cup\{\olra{K_3}\cup K_1,\olra{S_3}\}, & \mbox{if $k=3$,}\\
\ora{\mathcal H_2}(k+1,k-1)
\cup\{\olra{K_k}\cup K_1\}, & \mbox{if $k\ge 4$;}\end{array}\right.$$

(2) Let $k\ge 4$. Then $\ex(k+2,\ora{P_{k+1}})=(k+1)(k-1)$ and $\mathrm{EX}(k+2,\ora{P_{k+1}})=\ora{\mathcal H_2}(k+2,k-1)$;

(3) Let $n\ge 3$. Then $\ex(n,\ora{P_3})
=\left\lfloor\frac{n^2}{4}\right\rfloor$
and $\EX(n,\ora{P_3})=\left\{\begin{array}{lll}
\ora{\mathcal T_{n,2}}\cup
\{\olra{\Gamma_{n,2}}\}, & \mbox{if $n=3,4$,}\\
\ora{\mathcal T_{n,2}}, & \mbox{if $n\ge 5$;}\end{array}\right.$

(4) Let $n\ge 5$. Then $\ex(n,\ora{P_4})
=\left\lfloor\frac{n^2}{3}\right\rfloor$ and $\EX(n,\ora{P_4})=\left\{\begin{array}{lll}
\ora{\mathcal T_{n,3}}\cup\ora{\mathcal F_n}, & \mbox{if $5\le n\le 7$,}\\
\ora{\mathcal T_{n,3}}, & \mbox{if $n\ge 8$,}\end{array}\right.$ where $\ora{\mathcal F_n}$ consists of all $n$-vertex digraphs $\ora{D}$ such that
$\ora{D}$ or its reverse is isomorphic to one of the digraphs in $\{\olra{S_4}, 2\olra{K_2}\rightarrow K_1, \olra{K_3}\cup \olra{K_2}, (K_1\cup\olra{K_2})\rightarrow\overline{K}_2, \olra{K_2}\rightarrow\overline{K}_3,2\olra{K_3}, 2\olra{K_2}\rightarrow \overline{K}_2,2\olra{K_2}\rightarrow \overline{K}_3\}$.
\end{thm}

Zhou and Li \cite{ZhouLi2023} determined the
Tur\'an numbers and characterized all extremal
digraphs for directed paths when $n$ is
sufficiently large. Recently, Johnston, Palmer
and Sarkar \cite{JohnstonPalmerSarkar2026}
improved the bound on $n$, yielding the
following result.

\begin{thm}\cite{JohnstonPalmerSarkar2026,ZhouLi2023}\label{cite3}
For all $k\ge1$ and $n\ge50k^6$,
$$\ex(n,\ora{P_{k+1}})=t_{n,k}\mbox{\ and \ } \EX(n,\ora{P_{k+1}})
=\ora{\mathcal T_{n,k}}.$$
\end{thm}

For related Tur\'an-type problems, Huang and Lyu
\cite{HuangLyu2020} determined the Tur\'an number
and characterized all extremal digraphs for a
particular orientation of $C_4$ when $n\ge13$.
Huang, Lyu and Qiao \cite{HuangLyuQiao2019}
studied extremal digraphs avoiding distinct
directed walks of a given length with the same
endpoints, and Huang and Lyu
\cite{HuangLyuPaths2026} investigated the
Tur\'an numbers for digraphs avoiding multiple
directed paths of length two with common endpoints.
Zhou and Li \cite{ZhouLi2023} determined the
Tur\'an numbers and characterized all extremal
digraphs for directed cycles.
Montellano-Ballesteros \cite{MontellanoBallesteros2026}
also gave another proof of
$\ex(n,\ora{P_4})=t_{n,3}$ for $n\ge9$
via an anti-Ramsey result for directed
$4$-cycles. For further results on Tur\'an-type
problems for digraphs and oriented graphs,
we refer the reader to
\cite{GrzesikEtAl2024,GrzesikEtAl2026,HuangYang2026}.

In this paper, we determine $\ex(n,\ora{P_{k+1}})$
for all $k\ge1$ and $n\ge k+1$, and characterize
all extremal digraphs for $k\ge4$.

\begin{thm}\label{main1}
    Let $k\ge 1$ and $n\ge k+1$. Then $$\ex(n,\ora{P_{k+1}})=\max_{0\le \lambda\le k-1}\left\{\lambda(n-1)+t_{n-\lambda,k-\lambda}\right\}.$$
\end{thm}

For $k\ge1$, $n\ge k+1$ and $0\le \lambda\le k-1$,
let $\ora{J_{n,k,\lambda}}$ be an $n$-vertex digraph
with the following properties:
\begin{enumerate}[label=(\roman*),leftmargin=*,itemsep=3pt]
\item $V(\ora{J_{n,k,\lambda}})$ is the union of
pairwise disjoint sets $V_1,\ldots,V_{k-\lambda+1}$,
where $|V_s|=\lambda$ for some $1\le s\le k-\lambda+1$ and
$\lfloor\frac{n-\lambda}{k-\lambda}\rfloor\le |V_i|
\le\lceil\frac{n-\lambda}{k-\lambda}\rceil$
for $1\le i\le k-\lambda+1$ with $i\ne s$;
\item $\ora{J_{n,k,\lambda}}[V_s]=\olra{K_\lambda}$,
and $V_i$ is independent for
$1\le i\le k-\lambda+1$ with $i\ne s$;
\item $V_i\mapsto V_j$ for $1\le i<j\le k-\lambda+1$ (see Figure~\ref{fig:Jnka}).
\end{enumerate}

\begin{figure}[htbp]
\centering
\begin{tikzpicture}[
    scale=.78,transform shape,
    >=Stealth,
    every node/.style={font=\small},
    part/.style={
        draw,ellipse,
        minimum width=1.72cm,
        minimum height=1.10cm,
        inner sep=3pt
    },
    arc/.style={
        ->,line width=.55pt,
        shorten >=1pt,shorten <=1pt
    }
]

\node[part] (A) at (-6,0)
    {$\overline{K}_{|V_1|}$};
\node[part] (B) at (-2.75,0)
    {$\overline{K}_{|V_{s-1}|}$};
\node[part] (C) at (0,0)
    {$\olra{K_\lambda}$};
\node[part] (D) at (2.75,0)
    {$\overline{K}_{|V_{s+1}|}$};
\node[part] (E) at (6,0)
    {$\overline{K}_{|V_{k-\lambda+1}|}$};

\node[inner sep=0pt] (L) at (-4.375,0)
    {$\cdots$};
\node[inner sep=0pt] (R) at (4.375,0)
    {$\cdots$};

\draw[arc] (A.east) -- (L.west);
\draw[arc] (L.east) -- (B.west);
\draw[arc] (B.east) -- (C.west);
\draw[arc] (C.east) -- (D.west);
\draw[arc] (D.east) -- (R.west);
\draw[arc] (R.east) -- (E.west);

\draw[arc] (A.25)
    .. controls +(.60,.52) and +(-.60,.52) .. (B.155);
\draw[arc] (D.25)
    .. controls +(.60,.52) and +(-.60,.52) .. (E.155);

\draw[arc] (A.52)
    .. controls +(1.32,1.30) and +(-1.32,1.30) .. (C.117);
\draw[arc] (B.60)
    .. controls +(1.25,1.30) and +(-1.25,1.30) .. (D.120);
\draw[arc] (C.63)
    .. controls +(1.32,1.30) and +(-1.32,1.30) .. (E.128);

\draw[arc] (A.78)
    .. controls +(1.70,2.41) and +(-1.70,2.41) .. (D.90);
\draw[arc] (B.90)
    .. controls +(1.70,2.41) and +(-1.70,2.41) .. (E.102);

\draw[arc] (A.108)
    .. controls +(2.20,3.60) and +(-2.20,3.60) .. (E.72);

\end{tikzpicture}
\caption{The digraph $\ora{J_{n,k,\lambda}}$.}
\label{fig:Jnka}
\end{figure}

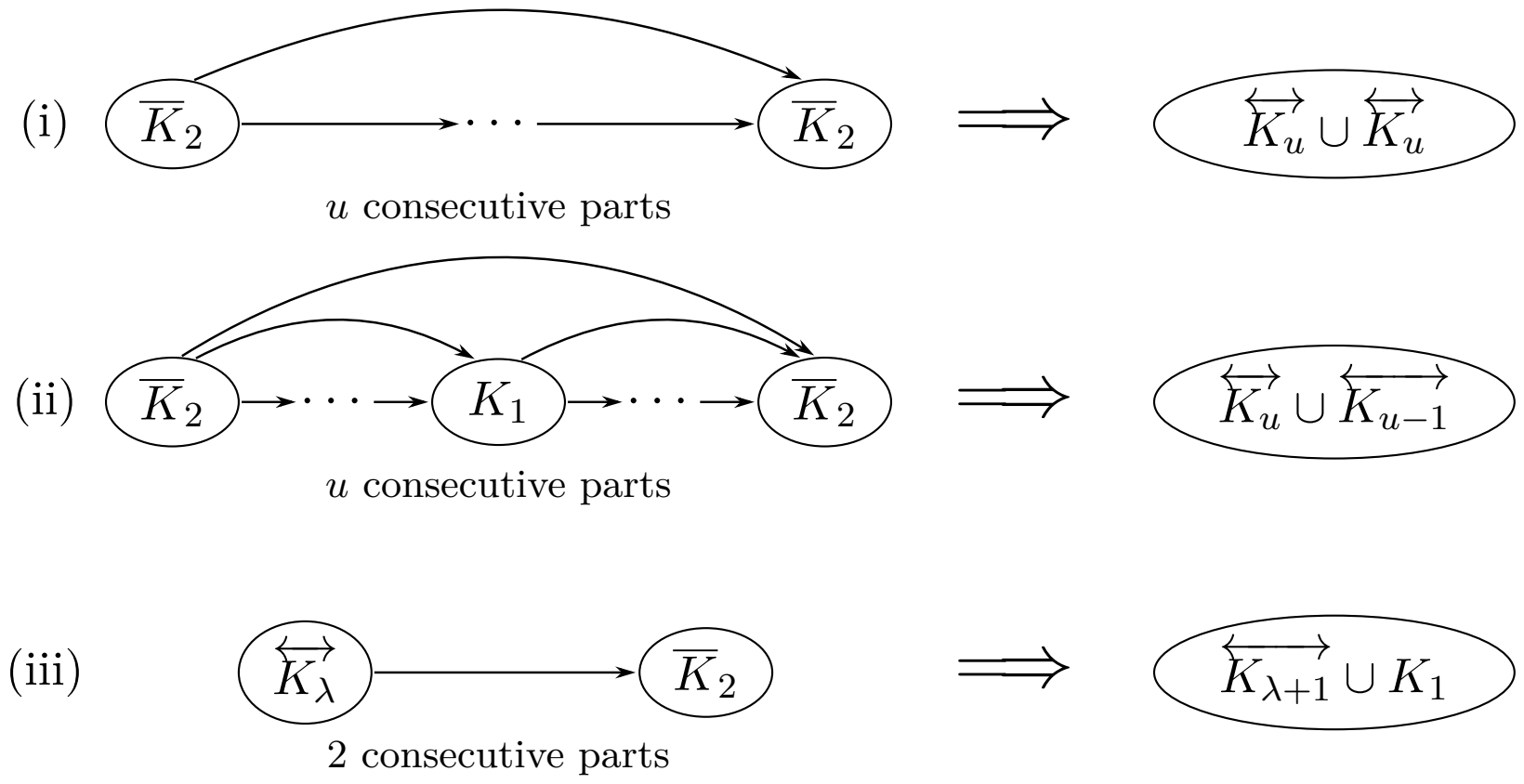
\begin{figure}[htbp]
\centering
\begin{tikzpicture}[
  scale=.90,transform shape,
  part/.style={
    draw,ellipse,minimum width=1.05cm,
    minimum height=.68cm,inner sep=1.5pt,
    font=\small
  },
  result/.style={
    draw,ellipse,minimum width=2.85cm,
    minimum height=.80cm,inner sep=2pt,
    font=\small
  },
  arc/.style={
    -{Stealth[length=1.45mm,width=.85mm]},
    line width=.47pt,
    shorten <=.4pt,shorten >=.6pt
  }
]

\node[font=\small] at (-6.56,0) {(i)};
\node[part] (A1) at (-5.55,0)
    {$\overline{K}_2$};
\node[inner sep=0pt] (A2) at (-2.97,0)
    {$\cdots$};
\node[part] (A3) at (-.39,0)
    {$\overline{K}_2$};

\draw[arc] (A1.east) -- (A2.west);
\draw[arc] (A2.east) -- (A3.west);
\draw[arc] (A1.65) to[bend left=23] (A3.115);

\node[font=\scriptsize] at (-2.97,-.68)
    {$u\text{ consecutive parts}$};
\node[font=\Large] at (1.11,0)
    {$\Longrightarrow$};
\node[result] at (3.64,0)
    {$\olra{K_u}\cup\olra{K_u}$};

\node[font=\small] at (-6.56,-2.2) {(ii)};
\node[part] (B1) at (-5.55,-2.2)
    {$\overline{K}_2$};
\node[inner sep=0pt] (B2) at (-4.26,-2.2)
    {$\cdots$};
\node[part] (B3) at (-2.97,-2.2)
    {$K_1$};
\node[inner sep=0pt] (B4) at (-1.68,-2.2)
    {$\cdots$};
\node[part] (B5) at (-.39,-2.2)
    {$\overline{K}_2$};

\draw[arc] (B1.east) -- (B2.west);
\draw[arc] (B2.east) -- (B3.west);
\draw[arc] (B3.east) -- (B4.west);
\draw[arc] (B4.east) -- (B5.west);

\draw[arc] (B1.63)
    to[bend left=28] (B3.117);
\draw[arc] (B3.63)
    to[bend left=28] (B5.117);
\draw[arc] (B1.80)
    to[bend left=32] (B5.100);

\node[font=\scriptsize] at (-2.97,-2.88)
    {$u\text{ consecutive parts}$};
\node[font=\Large] at (1.11,-2.2)
    {$\Longrightarrow$};
\node[result] at (3.64,-2.2)
    {$\olra{K_u}\cup\olra{K_{u-1}}$};

\node[font=\small] at (-6.56,-4.34) {(iii)};
\node[part] (C1) at (-4.50,-4.34)
    {$\olra{K_\lambda}$};
\node[part] (C2) at (-1.33,-4.34)
    {$\overline{K}_2$};

\draw[arc] (C1.east) -- (C2.west);

\node[font=\scriptsize] at (-2.97,-5.02)
    {$2\text{ consecutive parts}$};
\node[font=\Large] at (1.11,-4.34)
    {$\Longrightarrow$};
\node[result] at (3.64,-4.34)
    {$\olra{K_{\lambda+1}}\cup K_1$};

\end{tikzpicture}
\caption{The three operations defining
$\ora{\mathcal J_{n,k,\lambda}}$.}
\label{fig:J-operations}
\end{figure}

Let $\ora{\mathcal J_{n,k,\lambda}}$ be the family of digraphs
obtained from any $\ora{J_{n,k,\lambda}}$ by applying any number
of the following operations to its original parts, using each part at most once, without changing
any arcs between the selected vertices and the remaining vertices:
\begin{enumerate}[label=(\roman*),leftmargin=*,itemsep=3pt]
\item replace $u\ge2$ consecutive independent parts of
order $2$ by $\olra{K_u}\cup\olra{K_u}$;
\item if $\lambda=1$, replace $u\ge2$ consecutive parts
consisting of $K_1$ and $u-1$ independent parts of
order $2$ by $\olra{K_u}\cup\olra{K_{u-1}}$;
\item if $\lambda\ge1$, replace two consecutive parts
consisting of $\olra{K_\lambda}$ and one independent part
of order $2$ by $\olra{K_{\lambda+1}}\cup K_1$ (see Figure~\ref{fig:J-operations}).
\end{enumerate}

Define $$\ora{\mathcal J_{n,k}}
=\left\{\ora{D}\in\bigcup_{\lambda=0}^{k-1}\ora{\mathcal J_{n,k,\lambda}}:
a(\ora{D})=\max_{0\le \lambda\le k-1}
\{\lambda(n-1)+t_{n-\lambda,k-\lambda}\}\right\}.$$

\FloatBarrier

\begin{thm}\label{main2}
    Let $k\ge 4$ and $n\ge k+1$. Then $$\EX(n,\ora{P_{k+1}})=\ora{\mathcal J_{n,k}},$$ unless $(n,k)=(7,4)$, in which case $$\EX(7,\ora{P_5})=\ora{\mathcal J_{7,4}}\cup\left\{\olra{S_3}\rightarrow\overline{K}_3, \overline{K}_3\rightarrow\olra{S_3}, \olra{S_4}\rightarrow\overline{K}_2, \overline{K}_2\rightarrow\olra{S_4}\right\}.$$
\end{thm}

The structure of the paper is as follows. Let $\ora{D}$ be an $n$-vertex extremal digraph for $\ora{P_{k+1}}$.
In Section~\ref{sec:preli}, we construct a finite sequence of
extremal digraphs $\ora{D_0}=\ora{D},\ldots,\ora{D_m}$.
In Section~\ref{proof main1}, we partition $V(\ora{D_m})$ into
ordered parts and replace some of them to obtain
$\ora{J_{n,k,\lambda}}$ with the same number of arcs as $\ora{D}$,
proving the upper bound in Theorem~\ref{main1}. In Section~\ref{proof main2}, we use the structure of $\ora{D_m}$
to characterize the extremal digraphs in Theorem~\ref{main2}.

\section{Preliminaries}\label{sec:preli}

Let $\ora{C}$ be a directed cycle of order $c$ in a digraph $\ora{D}$.
Set $W=V(\ora{D})\setminus V(\ora{C})$. For $x\in W$, define
\[
\alpha_{\ora{D}}(x)=|N_{V(\ora{C})}^-(x)|
\qquad\text{and}\qquad
\beta_{\ora{D}}(x)=|N_{V(\ora{C})}^+(x)|,
\]
where the neighborhoods are taken in $\ora{D}$. For $1\le h\le c$, set
\[
R_h=\{x\in W:\alpha_{\ora{D}}(x)\ge h\}
\qquad\text{and}\qquad
R'_h=\{x\in W:\beta_{\ora{D}}(x)\ge c-h+1\}.
\]
Let $\ora{D_h}$ be obtained from $\ora{D}$ by replacing
$\ora{D}[V(\ora{C})]$ with $\olra{K_c}$, deleting all arcs between
$V(\ora{C})$ and $W$, and adding all arcs from $V(\ora{C})$ to $R_h$
and from $R'_h$ to $V(\ora{C})$.

\begin{lemma}\label{lem1}
Let $\ora{D}$ be a $\ora{P_{k+1}}$-free digraph and let $\ora{C}$ be
a longest directed cycle in a strong component of $\ora{D}$. Set
$c=|V(\ora{C})|$. Then the following hold.
\begin{enumerate}[label=(\roman*),leftmargin=*,itemsep=3pt]
\item $\ora{D_h}$ is $\ora{P_{k+1}}$-free for every $1\le h\le c$,
and $a(\ora{D_h})\ge a(\ora{D})$ for at least one $h$. If $\ora{D}$
is extremal, then $a(\ora{D_h})=a(\ora{D})$ for every $1\le h\le c$;

\item For every $1\le h\le c$, $\ora{D_h}[W]=\ora{D}[W]$ and
$\ora{D_h}[V(\ora{C})]=\olra{K_c}$. Moreover, $V(\ora{C})$ is the
vertex set of a strong component of $\ora{D_h}$, and every other
strong component of $\ora{D_h}$ is contained in a strong component
of $\ora{D}$;

\item For every $1\le h\le c$ and every $x\in W$, exactly one of
$V(\ora{C})\mapsto x$, $x\mapsto V(\ora{C})$, and
$a_{\ora{D_h}}[V(\ora{C}),\{x\}]=0$ holds in $\ora{D_h}$;

\item For every $1\le h\le c$, if $x,y\in W$ satisfy
$\alpha_{\ora{D}}(x)=\alpha_{\ora{D}}(y)$ and
$\beta_{\ora{D}}(x)=\beta_{\ora{D}}(y)$, then in $\ora{D_h}$ we have
$N_{V(\ora{C})}^-(x)=N_{V(\ora{C})}^-(y)$ and
$N_{V(\ora{C})}^+(x)=N_{V(\ora{C})}^+(y)$;

\item If $\ora{D}$ is extremal and $c\ge3$, then $\ora{D_h}=\ora{D}$
for every $1\le h\le c$.
\end{enumerate}
\end{lemma}

\begin{proof}
Let $\ora{P'}=x_1\cdots x_s$ be a directed
path in $\ora{D}[W]$. Then
\begin{equation}\label{eq1}
\alpha_{\ora{D}}(x_1)+\beta_{\ora{D}}(x_s)\le c.
\end{equation}
Otherwise, write
$\ora{C}=v_1v_2\cdots v_cv_1$ with subscripts
taken modulo $c$. Then there exists an index
$1\le i\le c$ such that
$v_ix_1,x_sv_{i+1}\in A(\ora{D})$.
Replacing the arc $v_iv_{i+1}$ of $\ora{C}$
by $v_i\ora{P'}v_{i+1}$ gives a longer
directed cycle in the same strong component,
a contradiction. In particular, taking
$s=1$ yields
\begin{equation}\label{eq2}
\alpha_{\ora{D}}(x)+\beta_{\ora{D}}(x)\le c
\qquad\text{for every }x\in W.
\end{equation}

Set $j=k-c\ge0$. We also have
\begin{equation}\label{eq3}
\parbox{0.9\linewidth}{\it If $s\ge j+1$, then $\alpha_{\ora{D}}(x_1)=\beta_{\ora{D}}(x_s)=0.$}
\end{equation}
Indeed, otherwise $\ora{P'}$ can be extended
through all vertices of $\ora{C}$ to a
directed path on at least
$c+s\ge k+1$ vertices, a contradiction.

Let $\ora{P''}=y_1\cdots y_t$ be a directed path
in $\ora{D}[W\setminus V(\ora{P'})]$. Then
\begin{equation}\label{eq4}
\parbox{0.9\linewidth}{\it If $s+t\ge j+1$, then $\beta_{\ora{D}}(x_s)+\alpha_{\ora{D}}(y_1)\le c.$}
\end{equation}
Otherwise, there exists an index
$1\le i\le c$ such that
$x_sv_i,v_{i-1}y_1\in A(\ora{D})$.
Thus $\ora{P'}v_i\cdots v_{i-1}\ora{P''}$
is a directed path on at least
$c+s+t\ge k+1$ vertices, a contradiction.

By \eqref{eq2} and \eqref{eq1}, respectively, we have \begin{equation}\label{eq5}
\parbox{0.9\linewidth}{\it $R_h\cap R'_h=\varnothing$ and there is no
directed path in $\ora{D}[W]$ from
$R_h$ to $R'_h$.}
\end{equation}

\begin{Claim}\label{claim2.1}
    $\ora{D_h}$ is $\ora{P_{k+1}}$-free for every $1\le h\le c$.
\end{Claim}

\begin{proof}[Proof of Claim~\ref{claim2.1}]
    By the construction of $\ora{D_h}$, we have $\ora{D_h}[W]=\ora{D}[W]$. Since $\ora{D}$ is $\ora{P_{k+1}}$-free, it suffices to consider a directed path $\ora{P}$ in $\ora{D_h}$ with $V(\ora{P})\cap V(\ora{C})\ne\varnothing$. The vertices of $\ora{P}$ in $V(\ora{C})$ must be consecutive. Otherwise, $\ora{P}$ contains a directed subpath $ux_1\cdots x_tv$, where $u,v\in V(\ora{C})$, $x_1\in R_h$, $x_t\in R'_h$, and $x_1,\ldots,x_t\in W$. Since $\ora{D_h}[W]=\ora{D}[W]$, this contradicts \eqref{eq5}.
    
    Let $\ora{P'}$ and $\ora{P''}$ be the initial and terminal subpaths of $\ora{P}$ outside $V(\ora{C})$, respectively, allowing either to be empty. Write $\ora{P'}=x_1\cdots x_s$ and $\ora{P''}=y_1\cdots y_t$, where $s,t\ge0$.

    If $t>0$, then $y_1\in R_h$, so $\alpha_{\ora{D}}(y_1)>0$. By \eqref{eq3}, we have $t\le j$. Similarly, if $s>0$, then $x_s\in R'_h$. Thus $\beta_{\ora{D}}(x_s)>0$. By \eqref{eq3}, $s\le j$. If both $s$ and $t$ are positive, then $\beta_{\ora{D}}(x_s)+\alpha_{\ora{D}}(y_1)\ge(c-h+1)+h=c+1.$ By \eqref{eq4}, $s+t\le j$. In all cases, $|V(\ora{P})|\le c+s+t\le c+j=k$. Therefore $\ora{D_h}$ is $\ora{P_{k+1}}$-free.
\end{proof}

Observe that
\begin{equation}\label{eq6}
    \sum_{h=1}^c(|R_h|+|R'_h|)=\sum_{x\in W}(\alpha_{\ora{D}}(x)+\beta_{\ora{D}}(x))=a_{\ora{D}}[V(\ora{C}),W].
\end{equation}
By the construction of $\ora{D_h}$, for every $1\le h\le c$, $$a(\ora{D_h})-a(\ora{D})=c(c-1)-a(\ora{D}[V(\ora{C})])+c(|R_h|+|R'_h|)-a_{\ora{D}}[V(\ora{C}),W].$$ Summing over $h$ and using \eqref{eq6}, we obtain
$$\begin{aligned}
\sum_{h=1}^c
\bigl(a(\ora{D_h})-a(\ora{D})\bigr)=&c\bigl(c(c-1)
-a(\ora{D}[V(\ora{C})])\bigr)+c\sum_{h=1}^c(|R_h|+|R'_h|)-c\bigl(a_{\ora{D}}[V(\ora{C}),W]\bigr)\\
=&c\bigl(c(c-1)
-a(\ora{D}[V(\ora{C})])\bigr)\ge 0.
\end{aligned}$$
Thus $a(\ora{D_h})\ge a(\ora{D})$ for at least one $h$. If $\ora{D}$
is extremal, then by Claim~\ref{claim2.1},
$a(\ora{D_h})\le a(\ora{D})$ for every
$1\le h\le c$. Thus $\sum_{h=1}^c
\bigl(a(\ora{D_h})-a(\ora{D})\bigr)=0$.
It follows that 
$a(\ora{D_h})=a(\ora{D})$ for every $1\le h\le c$. This proves (i). Furthermore, we have
\begin{equation}\label{eq6.1}
\parbox{0.9\linewidth}{\it If $\ora{D}$ is extremal, then $\ora{D}[V(\ora{C})]=\olra{K_c}$ and $c(|R_h|+|R'_h|)=a_{\ora{D}}[V(\ora{C}),W]$
for every $1\le h\le c$.}
\end{equation}

To prove (ii), fix $1\le h\le c$. As noted at the start of the proof of
Claim~\ref{claim2.1}, $\ora{D_h}$ and $\ora{D}$ induce the same
subdigraph on $W$. The construction of $\ora{D_h}$ also gives
$\ora{D_h}[V(\ora{C})]=\olra{K_c}$. Suppose that $\ora{C'}$ is a directed cycle in $\ora{D_h}$ with
$V(\ora{C'})\cap V(\ora{C})\ne\varnothing$ and
$V(\ora{C'})\cap W\ne\varnothing$. Then $\ora{C'}$ contains a directed path $x_1\cdots x_\ell$ with
$x_1,\ldots,x_\ell\in W$ and $ux_1,x_\ell v\in A(\ora{C'})$
for some $u,v\in V(\ora{C})$. Note that $x_1\in R_h$ and $x_\ell\in R'_h$. By $\ora{D_h}[W]=\ora{D}[W]$, this contradicts \eqref{eq5}. Thus $V(\ora{C})$ is the vertex set of a strong
component of $\ora{D_h}$. Every other strong component of $\ora{D_h}$
is a strong component of $\ora{D}[W]$,
and hence is contained in a strong component
of $\ora{D}$.

Since $R_h\cap R'_h=\varnothing$ by \eqref{eq5}, (iii) follows
from the construction of $\ora{D_h}$.

If $x,y\in W$ satisfy $\alpha_{\ora{D}}(x)=\alpha_{\ora{D}}(y)$ and
$\beta_{\ora{D}}(x)=\beta_{\ora{D}}(y)$, then $x\in R_h$ if and only if $y\in R_h$, and
$x\in R'_h$ if and only if $y\in R'_h$. By the construction of $\ora{D_h}$,
this proves (iv).

It remains to prove (v). Suppose that $\ora{D}$ is extremal and $c\ge3$.
By \eqref{eq6.1}, $\ora{D}[V(\ora{C})]=\olra{K_c}$.
We show that $\alpha_{\ora{D}}(x),\beta_{\ora{D}}(x)\in\{0,c\}$
for every $x\in W$.

First, there is no directed path of length at least two in $\ora{D}$
whose ends lie in $V(\ora{C})$ and whose internal vertices lie in $W$.
Otherwise, such a path from $u$ to $v$, together with a Hamilton
directed path from $v$ to $u$ in $\ora{D}[V(\ora{C})]$, would give a
directed cycle longer than $\ora{C}$ in the same strong component,
a contradiction. Hence the vertices of any directed path in $\ora{D}$
that lie in $V(\ora{C})$ appear consecutively on the path.

Suppose that $\alpha_{\ora{D}}(z)\ge2$ for some $z\in W$.
We claim that $\alpha_{\ora{D}}(z)=c$.
If $\ora{D}$ contains a directed path from $z$ to $V(\ora{C})$,
let $u$ be the first vertex of $V(\ora{C})$ on this path.
Since $\alpha_{\ora{D}}(z)\ge2$, there exists
$u'\in V(\ora{C})\setminus\{u\}$ such that $u'z\in A(\ora{D})$.
This gives a directed path from $u'$ to
$u$ in $\ora{D}$ with all internal vertices in $W$,
a contradiction. Hence $\ora{D}$ contains no
directed path from $z$ to $V(\ora{C})$.

Suppose that $\alpha_{\ora{D}}(z)<c$. Choose
$v\in V(\ora{C})$ with
$vz\notin A(\ora{D})$, and let
$\ora{D'}$ be obtained from $\ora{D}$
by adding the arc $vz$.
Since $\ora{D}$ is extremal,
$\ora{D'}$ contains a directed path
$\ora{P}$ on $k+1$ vertices passing
through the added arc $vz$. By the preceding observations, the vertices
of $\ora{P}$ in $V(\ora{C})$ form a
consecutive subpath ending at $v$.
Let $u$ be the first vertex of this subpath.
Since $\alpha_{\ora{D}}(z)\ge2$, there exists
$u''\in V(\ora{C})\setminus\{u\}$
such that $u''z\in A(\ora{D})$.
Replacing the subpath of $\ora{P}$ from
$u$ to $z$ by a Hamilton directed path
from $u$ to $u''$ in
$\ora{D}[V(\ora{C})]$, followed by $u''z$,
gives a directed path in $\ora{D}$
on at least $k+1$ vertices,
a contradiction. Hence $\alpha_{\ora{D}}(z)=c$.

By reversing all arcs, the same argument
applies to $\beta_{\ora{D}}(z)$. Therefore $$\alpha_{\ora{D}}(z),\beta_{\ora{D}}(z)\in\{0,1,c\}
\qquad\text{for every }z\in W.$$ For $2\le h\le c-1$, we have
$R_h=\{z\in W:\alpha_{\ora{D}}(z)=c\}$ and $R'_h=\{z\in W:\beta_{\ora{D}}(z)=c\}.$
In particular, $R'_1=R'_2$ and
$R_{c-1}=R_c$.
By \eqref{eq6.1}, $|R_h|+|R'_h|$ is the same for every $1\le h\le c$.
Thus $|R_1|=|R_2|$ and $|R'_{c-1}|=|R'_c|$. By the definitions of $R_h$ and $R'_h$,
$$\alpha_{\ora{D}}(z),\beta_{\ora{D}}(z)\in\{0,c\}
\qquad\text{for every }z\in W.$$ By \eqref{eq2}, for every $z\in W$,
exactly one of the following holds in
$\ora{D}$: $V(\ora{C})\mapsto z$,
$z\mapsto V(\ora{C})$, or there are
no arcs between $V(\ora{C})$ and $z$.
By the definitions of $R_h$ and $R'_h$,
the arcs between $V(\ora{C})$ and $W$
in $\ora{D_h}$ are exactly those in
$\ora{D}$. Since
$\ora{D}[V(\ora{C})]=\olra{K_c}$
and $\ora{D_h}[W]=\ora{D}[W]$,
we have $\ora{D_h}=\ora{D}$ for every
$1\le h\le c$, proving (v).
\end{proof}

By repeatedly applying Lemma~\ref{lem1} to an extremal digraph
$\ora{D}$, we can obtain a finite sequence of extremal digraphs
$\ora{D_0}=\ora{D},\ldots,\ora{D_m}$. The following lemma shows
that every strong component of $\ora{D_m}$ is a complete digraph
and describes the arcs between these components.

\begin{lemma}\label{lem2}
Let $\ora{D}\in\EX(n,\ora{P_{k+1}})$. By repeatedly applying
Lemma~\ref{lem1}, each time to a longest directed cycle in a strong
component of the current digraph, we can obtain a finite sequence
$\ora{D_0}=\ora{D},\ldots,\ora{D_m}$ of digraphs on $V(\ora{D})$,
where $m\ge0$, with the following properties:
\begin{enumerate}[label=(\roman*),leftmargin=*,itemsep=3pt]
\item Every $\ora{D_i}$ is extremal.

\item The digraph $\ora{D_m}$ has $q\ge1$ strong components with
vertex sets $V_1,\ldots,V_q$. There exist integers $t_1,\ldots,t_q$
such that $|V_i|\le t_i\le k$ and
$\ora{D_m}[V_i]=\olra{K_{|V_i|}}$ for every $1\le i\le q$.

\item For distinct $1\le i,j\le q$,
\begin{equation}\label{eq7}
V_i\mapsto V_j\text{ if }t_i+|V_j|\le t_j,
\quad\text{and}\quad V_i\nrightarrow V_j\text{ otherwise}.
\end{equation}
\end{enumerate}
\end{lemma}

\begin{proof}
We first construct the sequence, starting with the extremal digraph
$\ora{D_0}=\ora{D}$. As long as there is a strong component that is not a complete digraph,
apply Lemma~\ref{lem1} to a longest directed cycle in that component.
By Lemma~\ref{lem1}(ii), the vertices of the cycle induce a complete
digraph that is a strong component, and any strong component that
was already a complete digraph is preserved. Thus the number of
strong components that are complete digraphs strictly increases with
each application. Since this number is at most $n$, after at most
$n$ such applications every strong component is a complete digraph.

Next apply Lemma~\ref{lem1} once to a Hamilton directed cycle in each
strong component of order at least two. These applications preserve
the vertex sets of the strong components by Lemma~\ref{lem1}(ii),
so there are at most $n$ such applications. Let $m$ be the total number
of applications. This gives a finite sequence
$\ora{D_0},\ldots,\ora{D_m}$ on $V(\ora{D})$ with $m\le 2n$.

Since $\ora{D_0}$ is extremal, Lemma~\ref{lem1}(i) shows by induction
that every $\ora{D_i}$ is extremal. This proves (i).

To prove (ii), let $q$ be the number of strong components of
$\ora{D_m}$ and let $V_1,\ldots,V_q$ be their vertex sets. By the construction of the sequence, each $V_i$ induces
a complete digraph. Let $t_i$ be the maximum number of vertices in
a directed path in $\ora{D_m}$ ending in $V_i$. Then
$|V_i|\le t_i\le k$ for every $1\le i\le q$.

To prove (iii), we use the following claim.

\begin{Claim}\label{claim2.2}
Let $S$ be the vertex set of a strong component of $\ora{D_m}$.
For every vertex $x\notin S$, exactly one of $S\mapsto x$,
$x\mapsto S$, and no arcs between $S$ and $x$ holds in $\ora{D_m}$.
\end{Claim}

\begin{proof}[Proof of Claim~\ref{claim2.2}]
If $|S|=1$, the claim follows since two vertices joined by
opposite arcs lie in the same strong component.

Suppose $|S|\ge2$. By the construction of the sequence, there is
an index $r$ with $1\le r\le m$ such that $\ora{D_r}$ is obtained
from $\ora{D_{r-1}}$ by applying Lemma~\ref{lem1} to a Hamilton
directed cycle in the strong component of $\ora{D_{r-1}}$ with
vertex set $S$. By Lemma~\ref{lem1}(ii), $S$ is also the vertex set of a strong
component of $\ora{D_r}$. By Lemma~\ref{lem1}(iii),
Claim~\ref{claim2.2} holds for $S$ in $\ora{D_r}$. We now show by
induction on $i$ that Claim~\ref{claim2.2} holds for $S$ in
$\ora{D_i}$ for every $r\le i\le m$.

Let $r<i\le m$. By construction, $\ora{D_i}$ is obtained from
$\ora{D_{i-1}}$ by applying Lemma~\ref{lem1} to a Hamilton directed
cycle on $T$, where $T\ne S$ is the vertex set of a strong component
of $\ora{D_{i-1}}$. In $\ora{D_{i-1}}$, the induction hypothesis
implies that all vertices of $S$ have the same numbers of in-neighbors and
out-neighbors in $T$. By Lemma~\ref{lem1}(iii) and (iv), in
$\ora{D_i}$ we have $S\mapsto T$, $T\mapsto S$, or no arcs between
$S$ and $T$. By Lemma~\ref{lem1}(ii), the arcs between $S$ and
vertices outside $S\cup T$ are the same in $\ora{D_{i-1}}$ and
$\ora{D_i}$. Thus the conclusion holds in $\ora{D_i}$.
\end{proof}

Let $1\le i,j\le q$ be distinct. Suppose first
that $t_i+|V_j|\le t_j$ and that $x_ix_j\notin A(\ora{D_m})$
for some $x_i\in V_i$ and $x_j\in V_j$. By the extremality of
$\ora{D_m}$, the digraph obtained by adding $x_ix_j$ to
$\ora{D_m}$ contains a directed path $\ora{P}$ on $k+1$ vertices.
Since $\ora{D_m}$ is $\ora{P_{k+1}}$-free, $\ora{P}$ contains
$x_ix_j$. The initial subpath of $\ora{P}$ ending at $x_i$ lies in
$\ora{D_m}$ and has at most $t_i$ vertices. Let $x_j'$ be the last
vertex of $V_j$ on $\ora{P}$. Since the arcs after $x_ix_j$ belong
to $\ora{D_m}$ and $x_j,x_j'$ lie in the same strong component of
$\ora{D_m}$, the vertices of $\ora{P}$ from $x_j$
to $x_j'$ all lie in $V_j$. Thus the initial subpath ending at $x_j'$ has at most
$t_i+|V_j|\le t_j\le k$ vertices.

Let $w$ be the vertex immediately after $x_j'$ on $\ora{P}$, and let
$\ora{Q}$ be a directed path on $t_j$ vertices in $\ora{D_m}$ ending
in $V_j$. Every vertex of $\ora{P}$ after $x_j'$ lies outside $V_j$
and is reachable from $V_j$ in $\ora{D_m}$. No such vertex lies on
$\ora{Q}$, since otherwise it could also reach $V_j$ in $\ora{D_m}$
and would therefore lie in $V_j$. Since $x_j'w\in A(\ora{D_m})$
and $w\notin V_j$, Claim~\ref{claim2.2} with $S=V_j$ gives
$V_j\mapsto w$. Replacing the initial subpath of $\ora{P}$ ending
at $x_j'$ by $\ora{Q}$ therefore gives a directed path in
$\ora{D_m}$ on at least $k+1$ vertices, a contradiction. Hence
$V_i\mapsto V_j$.

Now suppose that $t_i+|V_j|>t_j$. If $x_ix_j\in A(\ora{D_m})$ for
some $x_i\in V_i$ and $x_j\in V_j$, then Claim~\ref{claim2.2} with
$S=V_j$ gives $x_i\mapsto V_j$. Applying Claim~\ref{claim2.2} with
$S=V_i$ to each vertex of $V_j$ gives $V_i\mapsto V_j$. A directed
path in $\ora{D_m}$ ending in $V_i$ cannot meet $V_j$, since otherwise
$V_i$ and $V_j$ would lie in the same strong component. Since $V_j$
induces a complete digraph, a directed path on $t_i$ vertices ending
in $V_i$ can be extended through all vertices of $V_j$. This gives
$t_i+|V_j|\le t_j$, a contradiction. Hence there is no arc from
$V_i$ to $V_j$, completing the proof of (iii).
\end{proof}

\section{Proof of Theorem~\ref{main1}}\label{proof main1}

The digraphs $\ora{J_{n,k,\lambda}}$ give the lower bound for
$\ex(n,\ora{P_{k+1}})$. For the upper bound, let $\ora{D}$ be an
extremal digraph and take the sequence
$\ora{D_0}=\ora{D},\ldots,\ora{D_m}$ given by Lemma~\ref{lem2}.
We apply Lemma~\ref{lem:ordered-parts} to partition
$V(\ora{D_m})$ into ordered parts and then use
Lemma~\ref{lem:replace-parts} to obtain $\ora{J_{n,k,\lambda}}$
for some $0\le\lambda\le k-1$, with
$a(\ora{J_{n,k,\lambda}})=a(\ora{D_m})=a(\ora{D})$.

\begin{lemma}\label{lem:ordered-parts}
Let $\ora{D_m}$ be the last digraph in the sequence given by
Lemma~\ref{lem2} for an extremal digraph $\ora{D}$. Then for some
integer $\sigma\ge1$, $\ora{D_m}$ can be written as
\begin{equation}\label{eq9}
\ora{D_m}=\ora{\Pi_1}\rightarrow\cdots\rightarrow\ora{\Pi_\sigma},
\end{equation}
where each part is a complete digraph, an independent set of
order at least two, or the disjoint union of two complete
digraphs of which at least one has order at least two.
\end{lemma}

\begin{proof}
By Lemma~\ref{lem2}(i)--(iii), $\ora{D_m}$ is extremal and
each of its strong components is a complete digraph.
Let $V_1,\ldots,V_q$ and $t_1,\ldots,t_q$ be as in
Lemma~\ref{lem2}. Set $n=|V(\ora{D_m})|$. Let $G$ be the
graph on $\{1,\ldots,q\}$ in which distinct vertices $i$ and $j$
are adjacent if and only if there are no arcs between $V_i$
and $V_j$. 

\begin{Claim}\label{claim3.1}
Let $i_0j_0$ be an edge of $G$ with $t_{i_0}\le t_{j_0}$, and set
$U=\{i\in V(G):t_i-|V_i|<t_{i_0}\le t_i\}$.
Then $G[U]$ is a complete graph and is the component of $G$
containing $i_0j_0$. Moreover, if $|U|\ge3$, then $|V_i|=1$
for every $i\in U$.
\end{Claim}

\begin{proof}[Proof of Claim~\ref{claim3.1}]
By the definition of $U$ and \eqref{eq7}, we have $i_0,j_0\in U$. For distinct $i,j\in U$, we have
$t_i\ge t_{i_0}>t_j-|V_j|$. Then by \eqref{eq7}, $G[U]$ is complete.

Let $r=|U|\ge2$ and let $S$ consist of one vertex from each $V_i$
with $i\in U$. To show that $G[U]$ is a component of $G$, we compare
$a(\ora{D_m})$ with $a(\ora{H})$, where
$\ora{H}=(\ora{D_m}-S)\rightarrow\overline{K}_r$.
Suppose that $\ora{D_m}-S$ contains a directed path $\ora{P}$ on
$k$ vertices. Let $V_{i_1},\ldots,V_{i_\ell}$ be the vertex sets
of the strong components of $\ora{D_m}$ visited by $\ora{P}$ in
order. By \eqref{eq7}, we have
$t_{i_{s-1}}+|V_{i_s}|\le t_{i_s}$ for $2\le s\le\ell$.
Thus the values $t_{i_1},\ldots,t_{i_\ell}$ strictly increase, so
the sets are distinct. Summing these inequalities and using
$|V_{i_1}|\le t_{i_1}$, we obtain $$k=|V(\ora{P})|\le \sum_{s=1}^{\ell}|V_{i_s}|\le t_{i_\ell}\le k.$$
Hence equality holds throughout. In particular, $\ora{P}$ contains
every vertex of each $V_{i_s}$, and $$t_{i_1}=|V_{i_1}|,\qquad
t_{i_s}-|V_{i_s}|=t_{i_{s-1}}\quad(2\le s\le\ell),\qquad
t_{i_\ell}=k.$$ 

Let $s$ be the smallest index in $\{1,\ldots,\ell\}$ such that
$t_{i_0}\le t_{i_s}$.
Such an index exists since $t_{i_\ell}=k\ge t_{i_0}$.
If $s=1$, then $t_{i_s}-|V_{i_s}|=0<t_{i_0}$. If $s\ge2$, then
$t_{i_s}-|V_{i_s}|=t_{i_{s-1}}<t_{i_0}$ by the choice of $s$.
Hence $i_s\in U$, so $\ora{P}$ contains the vertex of $S$ in
$V_{i_s}$, a contradiction. Thus $\ora{D_m}-S$ is $\ora{P_k}$-free,
and hence $\ora{H}$ is $\ora{P_{k+1}}$-free.

Since $G[U]$ is complete, there are $2\sum_{i\in U}(|V_i|-1)$ arcs
incident with $S$ in $\ora{D_m}[\bigcup_{i\in U}V_i]$. Each vertex
outside $\bigcup_{i\in U}V_i$ lies in a different strong component
from every vertex of $S$, so at most $r$ arcs join that vertex to $S$.
Since $a(\ora{H})=a(\ora{D_m}-S)+r(n-r)$ and $\ora{D_m}$ is extremal, $$0\ge a(\ora{H})-a(\ora{D_m})\ge r(n-r)-2\sum_{i\in U}(|V_i|-1)-r\left(n-\sum_{i\in U}|V_i|\right)=(r-2)\sum_{i\in U}(|V_i|-1)\ge0.$$ Hence equality holds throughout. For every $i\in U$ and
$j\in V(G)\setminus U$, there is an arc between the vertex
of $S$ in $V_i$ and each vertex of $V_j$. By the definition of $G$,
no edge of $G$ joins $U$ to $V(G)\setminus U$. Since $G[U]$ is
complete, it follows that $G[U]$ is a component of $G$. If $r\ge3$,
equality gives $|V_i|=1$ for every $i\in U$.
\end{proof}

Let $\sigma$ be the number of components of $G$. For each component
of $G$, take the union of the vertex sets of the corresponding strong
components of $\ora{D_m}$ as the vertex set of one part. A component
of $G$ of order at least two is complete by Claim~\ref{claim3.1}
applied to one of its edges. By the definition of $G$, a component of $G$ of order one
gives a complete digraph, and a component of $G$ of order two gives the
disjoint union of two complete digraphs. If the two corresponding strong
components of $\ora{D_m}$ each have order one, the part is an
independent set of order two. For a component of $G$
of order at least three, Claim~\ref{claim3.1} shows that all the
corresponding strong components of $\ora{D_m}$ have order one, so
the part is an independent set.

By \eqref{eq7}, $\mapsto$ is transitive on $\{V_1,\ldots,V_q\}$.
For vertices $i,j$ in distinct components of $G$, the definition
of $G$ and \eqref{eq7} give either $V_i\mapsto V_j$ or
$V_j\mapsto V_i$. If distinct vertices $j,j'$ in the same component
satisfy $V_j\mapsto V_i$ and $V_i\mapsto V_{j'}$, then
$V_j\mapsto V_{j'}$, contradicting $jj'\in E(G)$ by
Claim~\ref{claim3.1}. Hence the direction depends only on the
components of $G$ containing $i$ and $j$, and transitivity gives
the order in \eqref{eq9}.
\end{proof}

\begin{lemma}\label{lem:replace-parts}
Let $k\ge1$ and $n\ge k+1$, and let
$\ora{D}\in\EX(n,\ora{P_{k+1}})$ have a decomposition as in
Lemma~\ref{lem:ordered-parts}. If a part is
$\olra{K_{\eta_1}}\cup\olra{K_{\eta_2}}$, where
$\eta_1\ge\eta_2\ge1$ and $\eta_1\ge2$, then
$\eta_2\in\{1,\eta_1-1,\eta_1\}$. The part can be replaced as follows.

\begin{enumerate}[label=(\roman*),leftmargin=*,itemsep=3pt]
\item If $\eta_2=1$, the replacement is
$\olra{K_{\eta_1-1}}\rightarrow\overline{K}_2$.

\item If $\eta_2=\eta_1-1\ge2$, the replacement has one part $K_1$
and $\eta_1-1$ parts $\overline{K}_2$ in any order, with all arcs
from each part to every later part.

\item If $\eta_2=\eta_1$, the replacement is
$\overline{K}_2\rightarrow\cdots\rightarrow\overline{K}_2$ with
$\eta_1$ copies of $\overline{K}_2$.
\end{enumerate}
Each replacement preserves the number of vertices, the number of
arcs and the order of a longest directed path in the part. Replacing
all such parts gives a digraph $\ora{J_{n,k,\lambda}}$ for some
$0\le\lambda\le k-1$.
\end{lemma}

\begin{proof}
We first show that $\eta_2\in\{1,\eta_1-1,\eta_1\}$. Consider
replacing $\olra{K_{\eta_1}}\cup\olra{K_{\eta_2}}$ by
$\olra{K_{\eta_1-1}}\rightarrow\overline{K}_{\eta_2+1}$.
Both digraphs have order $\eta_1+\eta_2$ and a longest directed path
on $\eta_1$ vertices. By \eqref{eq9}, the replacement preserves
the order of a longest directed path in $\ora{D}$ and the number
of arcs between parts. The difference between the numbers of arcs in the original part and its replacement is $$\eta_1(\eta_1-1)+\eta_2(\eta_2-1)-(\eta_1-1)(\eta_1-2)-(\eta_1-1)(\eta_2+1)=(\eta_1-1)-\eta_2(\eta_1-\eta_2).$$ If $2\le\eta_2\le\eta_1-2$, then
$\eta_2(\eta_1-\eta_2)\ge2(\eta_1-2)>\eta_1-1$, so the replacement
gives a $\ora{P_{k+1}}$-free digraph with more arcs than $\ora{D}$,
a contradiction. Thus $\eta_2\in\{1,\eta_1-1,\eta_1\}$.

In (i), $\olra{K_{\eta_1-1}}\rightarrow\overline{K}_2$ has
$\eta_1+1$ vertices and $\eta_1(\eta_1-1)$ arcs. In (ii), the
replacement has $2\eta_1-1$ vertices and
$2(\eta_1-1)+4\binom{\eta_1-1}{2}=2(\eta_1-1)^2$ arcs. In (iii),
the replacement has $2\eta_1$ vertices and
$4\binom{\eta_1}{2}=2\eta_1(\eta_1-1)$ arcs. In each case, the
original part and the replacement have the same numbers of vertices
and arcs. Note that all three replacements preserve the order of a longest
directed path in the part.

Let $\ora{F}$ be obtained from $\ora{D}$ by replacing each part of
the form $\olra{K_{\eta_1}}\cup\olra{K_{\eta_2}}$ as in (i)--(iii). By \eqref{eq9}, the replacements preserve the number of arcs and the order of a longest directed path in $\ora{D}$, so
$\ora{F}$ is extremal. Note that each part of $\ora{F}$ is a complete digraph or an
independent set of order at least two.

If two parts of $\ora{F}$ are complete digraphs, replace them by
the complete digraph on the union of their vertex sets, at the
earlier of their two positions in $\ora{F}$. With arcs between
parts as in \eqref{eq9}, this increases the number of arcs and
preserves the order of a longest directed path, a contradiction.

Let $\lambda$ be the order of the part of $\ora{F}$ that is a
complete digraph (with $\lambda=0$ if no part is a complete digraph). Let $b$ be the
number of independent parts of order at least two.
A longest directed path in $\ora{F}$ has $\lambda+b\le k$ vertices,
and $b\ge1$ since $n>k$. If $\lambda+b<k$, adding one arc in an
independent set increases the order of a longest directed path
by one and gives a $\ora{P_{k+1}}$-free digraph with more arcs.
Thus $\lambda+b=k$ and $0\le\lambda\le k-1$.

Suppose that two parts of $\ora{F}$ are independent sets of orders
$x$ and $y$, where $x\ge y+2$. Move one vertex from the part of
order $x$ to the part of order $y$, with arcs between parts as in
\eqref{eq9}. This preserves the order of
a longest directed path and increases the number of arcs by
$(x-1)(y+1)-xy=x-y-1$, a contradiction. Thus the orders of the
independent sets differ by at most one, so $\ora{F}$ is of the
form $\ora{J_{n,k,\lambda}}$.
\end{proof}

\begin{proof}[Proof of Theorem~\ref{main1}]
For every $0\le\lambda\le k-1$, a longest directed path in
$\ora{J_{n,k,\lambda}}$ has $\lambda+(k-\lambda)=k$ vertices. Since $a(\ora{J_{n,k,\lambda}})=\lambda(\lambda-1)+\lambda(n-\lambda)
+t_{n-\lambda,k-\lambda}=\lambda(n-1)+t_{n-\lambda,k-\lambda}$, we have $\ex(n,\ora{P_{k+1}})\ge\max_{0\le \lambda\le k-1}\left\{\lambda(n-1)+t_{n-\lambda,k-\lambda}\right\}.$ By Lemmas~\ref{lem2}, \ref{lem:ordered-parts} and~\ref{lem:replace-parts},
we obtain $\ex(n,\ora{P_{k+1}})=\max_{0\le \lambda\le k-1}\left\{\lambda(n-1)+t_{n-\lambda,k-\lambda}\right\}.$
\end{proof}

\section{Proof of Theorem~\ref{main2}}\label{proof main2}

Let $\ora{D}$ be an extremal digraph and take the sequence
$\ora{D_0}=\ora{D},\ldots,\ora{D_m}$ given by Lemma~\ref{lem2}.
We first show that $\ora{D_m}\in\ora{\mathcal J_{n,k}}$, so
$\ora{D}\in\ora{\mathcal J_{n,k}}$ if $\ora{D}=\ora{D_m}$.
If $\ora{D}\ne\ora{D_m}$, we show that the last digraph in the
sequence that differs from $\ora{D_m}$ is isomorphic to one of
the four exceptional digraphs in Theorem~\ref{main2} and equals
$\ora{D}$.

\begin{lemma}\label{lem:extremal-classification}
Let $k\ge4$ and $n\ge k+1$, and let $\ora{D_m}$ be the last
digraph in the sequence given by Lemma~\ref{lem2} for an
extremal digraph $\ora{D}$. Then
$\ora{D_m}\in\ora{\mathcal J_{n,k}}$.
\end{lemma}

\begin{proof}
Apply Lemma~\ref{lem:ordered-parts} to $\ora{D_m}$ and then
Lemma~\ref{lem:replace-parts} to obtain $\ora{J_{n,k,\lambda}}$
for some $0\le\lambda\le k-1$. The replacements preserve
extremality, and each part of the resulting decomposition is a
complete digraph or an independent set of order at least two.
If two parts are complete digraphs, replace them by the complete
digraph on the union of their vertex sets. With arcs between
parts as in \eqref{eq9}, this increases the number of arcs and
preserves the order of a longest directed path, contrary to
extremality. Thus at most one part is a complete digraph.

Each replacement as in Lemma~\ref{lem:replace-parts}(i) or (ii)
produces a part that is a complete digraph, so at most one such
replacement is made. If (i) is used, the part on $V_s$ in the
definition of $\ora{J_{n,k,\lambda}}$ is $\olra{K_{\eta_1-1}}$,
so $\lambda=\eta_1-1$. If (ii) is used, the part on $V_s$ is
$K_1$, so $\lambda=1$.

The replacements in Lemma~\ref{lem:replace-parts}(i), (ii)
and (iii) are reversed by operations (iii), (ii) and (i),
respectively, in the definition of $\ora{\mathcal J_{n,k,\lambda}}$.
Since the replacements are made in disjoint parts, we recover
$\ora{D_m}$ from $\ora{J_{n,k,\lambda}}$ by reversing each
replacement. Since $\ora{D_m}$ is extremal, Theorem~\ref{main1} and the
definition of $\ora{\mathcal J_{n,k}}$ give
$\ora{D_m}\in\ora{\mathcal J_{n,k}}$.
\end{proof}

\begin{lemma}\label{lem:inverse-digon}
Let $k\ge4$ and $n\ge k+1$, and let
$\ora{D_0}=\ora{D},\ldots,\ora{D_m}$ be the sequence given by
Lemma~\ref{lem2} for an extremal digraph $\ora{D}$. Suppose that
$\ora{D}\ne\ora{D_m}$, and let $i$ be the largest index in
$\{1,\ldots,m\}$ for which $\ora{D_{i-1}}\ne\ora{D_i}$. Then
$(n,k)=(7,4)$, and either $\ora{D_{i-1}}$ or its reverse is
isomorphic to one of $$\olra{S_3}\rightarrow\overline{K}_3,
\qquad
\olra{S_4}\rightarrow\overline{K}_2.$$
\end{lemma}

\begin{proof}
Set $\ora{F}=\ora{D_{i-1}}$. Then $\ora{F}$ is extremal by
Lemma~\ref{lem2}(i), and $\ora{D_i}=\ora{D_m}$ by the choice of $i$.
We use the decomposition \eqref{eq9} of $\ora{D_m}$ to determine
$\ora{F}$.
Let $\ora{C}$ be a longest directed cycle in a strong component
of $\ora{F}$ such that $\ora{D_i}$ is obtained from $\ora{F}$
using $\ora{C}$. Since $\ora{D_i}\ne\ora{F}$, Lemma~\ref{lem1}(v)
implies that $\ora{C}$ has order two, say $\ora{C}=uvu$. Let $\ora{F_1}$ and $\ora{F_2}$ be obtained from $\ora{F}$ using
$\ora{C}$ in the construction above Lemma~\ref{lem1}, with $h=1$
and $h=2$, respectively. Then $\ora{D_m}\in\{\ora{F_1},\ora{F_2}\}$.
If $\ora{D_m}=\ora{F_2}$, then by construction, the reverse of
$\ora{D_m}$ is obtained from the reverse of $\ora{F}$ with $h=1$.
Since reversal preserves extremality, we may assume
$\ora{F_1}=\ora{D_m}$.

Set $W=V(\ora{F})\setminus V(\ora{C})$. By Lemma~\ref{lem1}(ii),
$V(\ora{C})$ is the vertex set of a strong component of $\ora{F_1}$. By \eqref{eq2}, $\alpha_{\ora{F}}(x)+\beta_{\ora{F}}(x)\le2$
for every $x\in W$. Set
$$\begin{aligned}
W_{1,0}&=\{x\in W:(\alpha_{\ora{F}}(x),\beta_{\ora{F}}(x))=(1,0)\},\\
W_{0,1}&=\{x\in W:(\alpha_{\ora{F}}(x),\beta_{\ora{F}}(x))=(0,1)\},\\
W_{1,1}&=\{x\in W:(\alpha_{\ora{F}}(x),\beta_{\ora{F}}(x))=(1,1)\}.
\end{aligned}$$
The construction of $\ora{F_1}$ changes only arcs between
$V(\ora{C})$ and $W_{1,0}\cup W_{0,1}\cup W_{1,1}$. It adds one
arc for each vertex of $W_{1,0}$, deletes one for each vertex of
$W_{0,1}$, and preserves the number of arcs between $V(\ora{C})$
and each vertex of $W_{1,1}$.
By Lemma~\ref{lem1}(i), $a(\ora{F_1})=a(\ora{F})$. Thus we have
\begin{equation}\label{eq12}
|W_{1,0}|=|W_{0,1}|.
\end{equation}
In $\ora{F_1}$, $V(\ora{C})\mapsto W_{1,0}\cup W_{1,1}$ and there
are no arcs between $V(\ora{C})$ and $W_{0,1}$.
By Lemma~\ref{lem1}(ii),
\begin{equation}\label{eq13}
\ora{F_1}[W]=\ora{F}[W].
\end{equation}

Let $\ora{\Pi_s}$ be the part of $\ora{F_1}$ in \eqref{eq9}
containing $V(\ora{C})$, and set $B=V(\ora{\Pi_s})\setminus V(\ora{C})$.
By Lemma~\ref{lem:ordered-parts}, $\ora{F_1}$ has no arcs between
$B$ and $V(\ora{C})$.
It follows from \eqref{eq9} that the vertices of
$W_{1,0}\cup W_{1,1}$ lie in parts after $\ora{\Pi_s}$.
Since $\ora{F}\ne\ora{F_1}$, \eqref{eq12} gives
$W_{1,0}\cup W_{1,1}\ne\emptyset$, so $s<\sigma$.
Set $R=\bigcup_{j=s+1}^{\sigma}V(\ora{\Pi_j})$.
By the construction of $\ora{F_1}$, \eqref{eq2} and \eqref{eq9},
we have
\begin{equation}\label{eq14}
\begin{gathered}
W_{0,1}\subseteq B,\qquad W_{1,0}\cup W_{1,1}\subseteq R,\\
\alpha_{\ora{F}}(z)\ge1\quad(z\in R),\qquad
\alpha_{\ora{F}}(z)=2\quad(z\in R\setminus(W_{1,0}\cup W_{1,1})).
\end{gathered}
\end{equation}

For $x_{1,1}\in W_{1,1}$, the two arcs between $x_{1,1}$ and
$V(\ora{C})$ in $\ora{F}$ form a directed cycle of order two,
since otherwise they form a directed cycle of order three
with an arc of $\ora{C}$. We may let $u$ be the vertex of
$\ora{C}$ such that $x_{1,1}u,ux_{1,1}\in A(\ora{F})$.
If $zx_{1,1}\in A(\ora{F})$ for some $z\in R\setminus\{x_{1,1}\}$,
then $\alpha_{\ora{F}}(z)\ge1$ by \eqref{eq14}, giving the
directed cycle $uzx_{1,1}u$ or $uvzx_{1,1}u$ in $\ora{F}$,
contrary to the choice of $\ora{C}$. Hence $R$ contains no
in-neighbor of $x_{1,1}$ in $\ora{F}$. Since $R\subseteq W$, the
same holds in $\ora{F_1}$ by \eqref{eq13}. It follows from
\eqref{eq9} that
\begin{equation}\label{eq15}
\parbox{0.9\linewidth}{\it $W_{1,1}\subseteq V(\ora{\Pi_{s+1}})$ and each vertex of $W_{1,1}$ forms a strong component of
order one in $\ora{F_1}$.}
\end{equation}

We consider two cases according to whether $B$ is empty.
If $B\ne\emptyset$, we show that $\ora{F}$ contains a directed
path on more than $k$ vertices, a contradiction. If $B=\emptyset$, we determine the arcs of $\ora{F}$ between
$V(\ora{C})$ and $W$. For $1\le j\le\sigma$, let $\tau_j$ be the order of a longest
directed path in the part $\ora{\Pi_j}$ of $\ora{F_1}$. The replacements in Lemma~\ref{lem:replace-parts} give an
extremal digraph $\ora{J_{n,k,\lambda}}$ and preserve the order
of a longest directed path in $\ora{F_1}$. Since a longest
directed path in $\ora{J_{n,k,\lambda}}$ has $k$ vertices,
\eqref{eq9} gives $\sum_{j=1}^{\sigma}\tau_j=k$.

\begin{Claim}\label{claim4.1}
If a directed path $\ora{P}$ in $\ora{F}$ has both ends in $W$ and $V(\ora{P})\subseteq V(\ora{\Pi_s})\cup V(\ora{\Pi_{s+1}})$,
then $|V(\ora{P})|\le\tau_s+\tau_{s+1}$.
\end{Claim}

\begin{proof}[Proof of Claim~\ref{claim4.1}]
All vertices in the parts before $\ora{\Pi_s}$ and after
$\ora{\Pi_{s+1}}$ lie in $W$. Since both ends of $\ora{P}$ lie
in $W$ and $V(\ora{P})\subseteq V(\ora{\Pi_s})\cup V(\ora{\Pi_{s+1}})$, \eqref{eq9} and \eqref{eq13} allow us to extend $\ora{P}$
in $\ora{F}$ by a longest directed path in each of these parts.
The resulting path has $|V(\ora{P})|+\sum_{j=1}^{\sigma}\tau_j-\tau_s-\tau_{s+1}=|V(\ora{P})|+k-\tau_s-\tau_{s+1}$
vertices, which is at most $k$ since $\ora{F}$ is
$\ora{P_{k+1}}$-free.
\end{proof}

{\bf Case 1. $B\ne\emptyset$.}
Set $b=|B|$. By Lemma~\ref{lem:ordered-parts} and \eqref{eq13},
$\ora{F}[B]=\ora{F_1}[B]$ is a complete digraph and
$\tau_s=\max\{2,b\}$.

We first show that $W_{1,1}\ne\emptyset$. If $W_{0,1}=\emptyset$,
then $W_{1,0}=\emptyset$ by \eqref{eq12}, so $W_{1,1}\ne\emptyset$
since $\ora{F}\ne\ora{F_1}$. Suppose $W_{0,1}\ne\emptyset$. Choose
$x_{0,1}\in W_{0,1}$ and assume $x_{0,1}u\in A(\ora{F})$.
Let $y$ be the first vertex of a longest directed path in
$\ora{\Pi_{s+1}}$. By \eqref{eq14}, $uy$ or $vy$ is an arc of
$\ora{F}$. Thus, using \eqref{eq13}, we can join a Hamilton
directed path in $B$ ending at $x_{0,1}$ to the path starting
at $y$ through $u$ or through $u,v$, respectively. The resulting
path in $\ora{F}$ has both ends in $W$ and at least
$b+1+\tau_{s+1}$ vertices. By Claim~\ref{claim4.1},
$b+1\le\tau_s$. So $b=1$. By \eqref{eq12} and \eqref{eq14},
$|W_{0,1}|=|W_{1,0}|=1$. Moreover, we have $\ora{\Pi_s}=\olra{K_2}\cup K_1$. If a part of
$\ora{F_1}$ after $\ora{\Pi_s}$ has order one, replace it and
$\ora{\Pi_s}$ by $\olra{K_2}\rightarrow\overline{K}_2$ at the
position of $\ora{\Pi_s}$. With all arcs from each part to every
later part as in \eqref{eq9}, this increases the number of arcs and preserves the order of
a longest directed path, contradicting the extremality of $\ora{F_1}$.
Thus every part after $\ora{\Pi_s}$ has order at least two. By
Lemma~\ref{lem:ordered-parts}, each part after
$\ora{\Pi_s}$ has longest directed paths
starting at two distinct vertices, so we can choose one starting
outside $W_{1,0}$. Such a path in $\ora{\Pi_{s+1}}$ must start in $W_{1,1}$.
Otherwise, \eqref{eq14} allows us to precede it by $x_{0,1}uv$.
The resulting path in $\ora{F}$ has both ends in $W$ and
$3+\tau_{s+1}>\tau_s+\tau_{s+1}$ vertices, contrary to
Claim~\ref{claim4.1}.

We now construct a directed path in $\ora{F}$ using all $b+2$
vertices of $\ora{\Pi_s}$ and at least $\tau_j$ vertices of each
other part $\ora{\Pi_j}$. Choose $x_{1,1}\in W_{1,1}$ and assume
$x_{1,1}u,ux_{1,1}\in A(\ora{F})$. If $\tau_{s+1}=1$, then we use only $x_{1,1}$ from $\ora{\Pi_{s+1}}$.
If $\tau_{s+1}\ge2$, then we choose a longest directed path in
$\ora{\Pi_{s+1}}$ starting outside $W_{1,0}$.
By Lemma~\ref{lem:ordered-parts}, the chosen path lies in a
strong component of order at least two and hence avoids
$W_{1,1}$ by \eqref{eq15}. For each $j>s+1$, choose a longest
directed path in $\ora{\Pi_j}$ starting outside $W_{1,0}$. Thus each chosen path after $v$ starts in $R\setminus(W_{1,0}\cup W_{1,1})$
by \eqref{eq15}. By \eqref{eq9}, \eqref{eq13} and \eqref{eq14},
a Hamilton directed path in $B$ followed by $x_{1,1},u,v$
extends to a directed path in $\ora{F}$ using a longest
directed path in each part before $\ora{\Pi_s}$ and the
chosen paths. The resulting path has at least
$b+2+\sum_{j\ne s}\tau_j=k-\tau_s+b+2>k$ vertices, a contradiction.

{\bf Case 2. $B=\emptyset$.}
By \eqref{eq12} and \eqref{eq14}, $W_{1,0}=W_{0,1}=\emptyset$. Since $\ora{F}\ne\ora{F_1}$, $W_{1,1}\ne\emptyset$.
Apply Lemma~\ref{lem:replace-parts} to $\ora{F_1}$ to obtain an
extremal digraph $\ora{J_{n,k,\lambda}}$ with
$\ora{\Pi_s}=\olra{K_2}$ as a part. Hence $\lambda=2$ by the
definition of $\ora{J_{n,k,\lambda}}$. If a part of $\ora{J_{n,k,2}}$ is $K_1$, replacing it and $\olra{K_2}$ by $\olra{K_3}$
gives $\ora{J_{n,k,3}}$ with two more arcs, contradicting extremality.
Thus every independent part of $\ora{J_{n,k,2}}$ has order at least two.

Consider any two independent parts of $\ora{J_{n,k,2}}$.
Since the number of arcs depends only on the orders of the parts,
we may place these two parts and $\olra{K_2}$ consecutively. If
both independent parts have order two, replace the three parts
by $\olra{K_3}\rightarrow\overline{K}_3$, giving $15$ arcs in
place of $14$. If the two independent parts have orders $d,e\ge3$, replace the three
parts by four independent parts of orders $2,2,d-1,e-1$,
increasing the number of arcs by $d+e-5>0$. Each replacement keeps all arcs between these
vertices and the remaining parts. Both replacements preserve
the order of a longest directed path, contrary to extremality.
Since the $k-2\ge2$ independent parts have order at least two
and their orders differ by at most one, there are exactly two independent parts and their sizes are two and three. Thus $(n,k)=(7,4)$.

A replacement in Lemma~\ref{lem:replace-parts}(i) or (ii) would
give $\ora{J_{n,k,2}}$ a second part that is a complete digraph
(possibly $K_1$). A replacement in Lemma~\ref{lem:replace-parts}(iii) would give $\ora{J_{n,k,2}}$ at least two
independent parts of size two. Thus the parts of $\ora{F_1}$
are $\olra{K_2}$, $\overline{K}_2$ and $\overline{K}_3$, so
$\tau_s+\tau_{s+1}=2+1=3$. 

We may let $x_{1,1}\in W_{1,1}$ and $x_{1,1}u,ux_{1,1}\in A(\ora{F})$. If $vy\in A(\ora{F})$ for
some $y\in V(\ora{\Pi_{s+1}})$, then $y\ne x_{1,1}$ since
$\alpha_{\ora{F}}(x_{1,1})=1$. The directed path $x_{1,1}uvy$
in $\ora{F}$ has four vertices in
$V(\ora{\Pi_s})\cup V(\ora{\Pi_{s+1}})$ by \eqref{eq15} and
both ends in $W$, contrary to Claim~\ref{claim4.1}. By \eqref{eq14}, any $y\in V(\ora{\Pi_{s+1}})\setminus W_{1,1}$
would satisfy $vy\in A(\ora{F})$. Thus $W_{1,1}=V(\ora{\Pi_{s+1}})$
by \eqref{eq15}, and each vertex of $W_{1,1}$ forms a directed
cycle of order two with $u$ in $\ora{F}$. By \eqref{eq13}, the
two independent parts of $\ora{F_1}$ are independent in
$\ora{F}$. Hence $V(\ora{C})\cup V(\ora{\Pi_{s+1}})$ induces
$\olra{S_3}$ or $\olra{S_4}$ in $\ora{F}$, according as
$\ora{\Pi_{s+1}}$ has order two or three. Since $\ora{F}$ and $\ora{F_1}$ differ only in arcs between
$V(\ora{C})$ and $V(\ora{\Pi_{s+1}})$, \eqref{eq9} gives one
of the stated forms for $\ora{F}$ or its reverse.
\end{proof}

\begin{proof}[Proof of Theorem~\ref{main2}]
Let $\ora{D}$ be extremal, and take the sequence
$\ora{D_0}=\ora{D},\ldots,\ora{D_m}$ given by Lemma~\ref{lem2}.
If $\ora{D}=\ora{D_m}$, Lemma~\ref{lem:extremal-classification}
gives $\ora{D}\in\ora{\mathcal J_{n,k}}$.

If $\ora{D}\ne\ora{D_m}$, let $i$ be the largest index in $\{1,\ldots,m\}$ with
$\ora{D_{i-1}}\ne\ora{D_i}$. By Lemma~\ref{lem:inverse-digon},
$(n,k)=(7,4)$ and $\ora{D_{i-1}}$ is isomorphic to one of the
four exceptional digraphs in Theorem~\ref{main2}. By
Lemma~\ref{lem1}(ii), each $\ora{D_j}$ with $1\le j\le m$ has
a strong component that is a complete digraph of order at least
two. The only strong component of $\ora{D_{i-1}}$ of order at least
two is isomorphic to $\olra{S_3}$ or $\olra{S_4}$. Hence $i=1$ and
$\ora{D}=\ora{D_{i-1}}$.

Conversely, every member of $\ora{\mathcal J_{n,k}}$ is
$\ora{P_{k+1}}$-free by construction and has
$\ex(n,\ora{P_{k+1}})$ arcs by definition and Theorem~\ref{main1}.

Each of the four exceptional digraphs is $\ora{P_5}$-free, and $a(\olra{S_3}\rightarrow\overline{K}_3)
=a(\olra{S_4}\rightarrow\overline{K}_2)=18.$ Since $\ex(7,\ora{P_5})=18$ by Theorem~\ref{main1}, both
digraphs and their reverses are extremal.
\end{proof}

\section*{Acknowledgements}

The author thanks Jiangdong Ai and Binlong Li for helpful discussions.


\begin{thebibliography}{99}

\bibitem{BermondEtAl1980}
J.-C. Bermond, D.~Sotteau, A.~Germa and M.-C. Heydemann,
Chemins et circuits dans les graphes orient\'es,
\emph{Ann. Discrete Math.} \textbf{8} (1980), 293--309.
\href{https://doi.org/10.1016/S0167-5060(08)70891-4}
{doi:10.1016/S0167-5060(08)70891-4}.

\bibitem{BrownErdosSimonovits1973}
W.~G. Brown, P.~Erd\H{o}s and M.~Simonovits,
Extremal problems for directed graphs,
\emph{J. Combin. Theory Ser. B} \textbf{15} (1973), 77--93.
\href{https://doi.org/10.1016/0095-8956(73)90034-8}
{doi:10.1016/0095-8956(73)90034-8}.

\bibitem{BrownHarary1970}
W.~G. Brown and F.~Harary,
Extremal digraphs,
in \emph{Combinatorial Theory and Its Applications, I},
Colloq. Math. Soc. J\'anos Bolyai \textbf{4} (1970), 135--198.

\bibitem{ErdosGallai1959}
P.~Erd\H{o}s and T.~Gallai,
On maximal paths and circuits of graphs,
\emph{Acta Math. Acad. Sci. Hungar.} \textbf{10} (1959), 337--356.
\href{https://doi.org/10.1007/BF02024498}
{doi:10.1007/BF02024498}.

\bibitem{FaudreeSchelp1975}
R.~J. Faudree and R.~H. Schelp,
Path Ramsey numbers in multicolorings,
\emph{J. Combin. Theory Ser. B} \textbf{19} (1975),
no.~2, 150--160.
\href{https://doi.org/10.1016/0095-8956(75)90080-5}
{doi:10.1016/0095-8956(75)90080-5}.

\bibitem{GrzesikEtAl2024}
A.~Grzesik, J.~Jaworska, B.~Kielak, A.~Novik and
T.~\'Slusarczyk,
Tur\'an problems for oriented graphs,
\emph{Ann. Comb.} \textbf{28} (2024), 1303--1322.
\href{https://doi.org/10.1007/s00026-024-00687-1}
{doi:10.1007/s00026-024-00687-1}.

\bibitem{GrzesikEtAl2026}
A.~Grzesik, J.~Jaworska, B.~Kielak, P.~Kuc
and T.~\'Slusarczyk,
Generalized Tur\'an problem for directed cycles,
\emph{J. Graph Theory} (2026), published online.
\href{https://doi.org/10.1002/jgt.70135}
{doi:10.1002/jgt.70135}.

\bibitem{HuangLyuQiao2019}
Z.~Huang, Z.~Lyu and P.~Qiao,
A Tur\'an problem on digraphs avoiding distinct
walks of a given length with the same endpoints,
\emph{Discrete Math.} \textbf{342} (2019),
no.~6, 1703--1717.
\href{https://doi.org/10.1016/j.disc.2019.02.002}
{doi:10.1016/j.disc.2019.02.002}.

\bibitem{HuangLyu2020}
Z.~Huang and Z.~Lyu,
Extremal digraphs avoiding an orientation of $C_4$,
\emph{Discrete Math.} \textbf{343} (2020),
no.~5, Paper No.~111827.
\href{https://doi.org/10.1016/j.disc.2020.111827}
{doi:10.1016/j.disc.2020.111827}.

\bibitem{HuangLyuPaths2026}
Z.~Huang and Z.~Lyu,
Extremal digraphs containing at most $t$ paths
of length 2 with the same endpoints,
\emph{Discrete Appl. Math.} \textbf{388} (2026),
1--10.
\href{https://doi.org/10.1016/j.dam.2026.02.043}
{doi:10.1016/j.dam.2026.02.043}.

\bibitem{HuangYang2026}
Z.~Huang and C.~Yang,
Extremal oriented graphs avoiding
1-subdivision of an in-star,
\emph{Discrete Appl. Math.} \textbf{385} (2026),
134--145.
\href{https://doi.org/10.1016/j.dam.2026.01.011}
{doi:10.1016/j.dam.2026.01.011}.

\bibitem{JohnstonPalmerSarkar2026}
D.~P. Johnston, C.~Palmer and A.~Sarkar,
On the Tur\'an number of the directed path,
arXiv:2607.10036v1 (2026).
\href{https://doi.org/10.48550/arXiv.2607.10036}
{doi:10.48550/arXiv.2607.10036}.

\bibitem{MontellanoBallesteros2026}
J.~J. Montellano-Ballesteros,
Rainbow directed cycles of order 4 in the complete
biorientation of $K_n$,
\emph{Ann. Comb.} (2026).
\href{https://doi.org/10.1007/s00026-026-00851-9}
{doi:10.1007/s00026-026-00851-9}.


\bibitem{SotteauWojda1986}
D.~Sotteau and A.~P. Wojda,
Digraphs without directed path of length two or three,
\emph{Discrete Math.} \textbf{58} (1986),
no.~1, 105--108.
\href{https://doi.org/10.1016/0012-365X(86)90193-7}
{doi:10.1016/0012-365X(86)90193-7}.

\bibitem{Turan1954}
P.~Tur\'an,
On the theory of graphs,
\emph{Colloq. Math.} \textbf{3} (1954), 19--30.
\href{https://doi.org/10.4064/cm-3-1-19-30}
{doi:10.4064/cm-3-1-19-30}.

\bibitem{ZhouLi2023}
W.~Zhou and B.~Li,
The Tur\'an number of directed paths and oriented cycles,
\emph{Graphs Combin.} \textbf{39} (2023),
no.~3, Paper No.~47, 24~pp.
\href{https://doi.org/10.1007/s00373-023-02647-7}
{doi:10.1007/s00373-023-02647-7}.

\end{thebibliography}
\end{document}